\documentclass{amsart}
\author{Julien Melleray}
\address{Université Lyon 1, Ecole Centrale de Lyon, INSA Lyon, Université Jean Monnet, CNRS, ICJ, UMR 5208, Villeurbanne, France}
\usepackage{amssymb}
\usepackage{mathpazo}
\usepackage[hidelinks]{hyperref}
\usepackage[backend=biber,style=alphabetic, isbn=false, doi=false, url=false, giveninits=true]{biblatex} 
\usepackage{my-macros}
\numberwithin{equation}{section}
\newcommand{\emb}[2]{\begin{pmatrix}\mathbf{#2} \\ \mathbf{#1} \end{pmatrix}}

\title{A negative answer to the unique ergodicity problem}
\date{December 21, 2026}

\begin{document}
\begin{abstract}
We show that there exist minimal homeomorphisms of the Cantor space which are not uniquely ergodic and such that the closure of their full group has a metrizable universal minimal flow. This gives the first examples of amenable Polish groups with metrizable universal minimal flow which are not uniquely ergodic, answering a question of Angel, Kechris and Lyons. In fact, the universal minimal flows of our examples admit continuum many ergodic invariant probability measures. The combinatorial result underlying this construction is that the class of naturally ordered finite Boolean algebras endowed with a fixed finite number of strictly positive rational probability measures has the Ramsey property. We deduce this from the ``homogeneous dual Ramsey theorem'' recently proved by Hubi\v cka, Kone\v cn\'y, Soki\'c and Todor\v cevi\'c.
\end{abstract}
\maketitle

\section{Introduction}

Recall that a Polish group $G$ is said to be \emph{uniquely ergodic} if any minimal action of $G$ on a compact Hausdorff space admits a unique invariant Borel probability measure. In \cite[Question~15.1]{AKL}, Angel, Kechris and Lyons asked the following question, known as the \emph{unique ergodicity problem}.

\begin{question}
Let $G$ be an amenable Polish group with metrizable universal minimal flow. Is $G$ uniquely ergodic?
\end{question}

The purpose of this note is to answer this question in the negative. The examples we consider here were suggested quite some time ago in joint work with T.~Ibarluc\'ia \cite{IM}; we discuss them now.

Given a minimal homeomorphism $\varphi$ of a Cantor space $X$, denote by $G_\varphi$ the closure, in $\Homeo(X)$, of the full group of $\varphi$, i.e., of the group of all homeomorphisms of $X$ which map each $\varphi$-orbit onto itself. As pointed out in \cite{IM}, it follows from a theorem of Glasner--Weiss \cite{GW} that $G_\varphi$ is made up of all homeomorphisms of $X$ which preserve every $\varphi$-invariant probability measure. In particular, the actions of $G_\varphi$ and $\varphi$ on $X$ have the same invariant probability measures. The former action is of course minimal, and $G_\varphi$ is amenable \cite[Proposition~5.8]{IM} and Polish since it is closed in $\Homeo(X)$.

Thus, as pointed out in \cite{IM} immediately after Question~5.9, all one needs to do to answer negatively the unique ergodicity problem is to find \emph{one} minimal homeomorphism $\varphi$ which is not uniquely ergodic and is such that $G_\varphi$ has a metrizable universal minimal flow. The first condition is easy to fulfill using the arguments of \cite{IM}, or of the later paper \cite{M} which used Fraïssé-theoretic arguments to give a proof of Downarowicz's theorem according to which any abstract metrizable Choquet simplex can be realized as the set of invariant measures of some minimal homeomorphism.

It is much harder to satisfy the second condition. To prove metrizability of the universal minimal flow of a nonarchimedean Polish group one needs to prove a Ramsey-type theorem; the particular statement required here appeared to be extremely difficult to prove, and indeed resisted spirited efforts for a number of years. In a major breakthrough, partially assisted by AI but following years of human work, Hubi\v cka, Kone\v cn\'y, Soki\'c and Todor\v cevi\'c \cite{HKST} managed to establish a statement which is very close to what we need. It follows from their ``homogeneous dual Ramsey theorem'' that the class of naturally ordered finite Boolean algebras endowed with a strictly positive rational probability measure has the Ramsey property.

This is almost, but not quite, the Ramsey theorem required to make our approach work; we need to replace a single probability measure by a finite family of probability measures and still obtain a Ramsey theorem.
Before the results of \cite{HKST} were announced, the author had already worked out that this it relatively straightforward to do, and this is the result we present here.

Let us explain the idea in the case of two measures $\mu,\nu$. Applying the one-measure result twice, we would like to take the product of the two Boolean algebras thus obtained, each measure being carried by the corresponding factor. If we directly apply the dual homogeneous Ramsey theorem and a standard product argument, we are not going to obtain measures that only take strictly positive values. Dealing with this issue requires a short preparatory lemma - we first extend the segment with endpoints $\mu,\nu$ a little, which we can do since we are dealing with finitely many atoms. We may then use the natural product argument with these new endpoints, and recover the measures we wanted by taking strictly positive convex combinations.

This enables us to prove the following theorem.

\begin{theorem*}
For any positive integer $d$, there exists a minimal homeomorphism $\varphi$ of a Cantor space with exactly $d$ ergodic invariant probability measures and such that the universal minimal flow of $G_\varphi$ is metrizable. For $d \ge 2$, the universal minimal flow of $G_\varphi$ carries a continuum of ergodic invariant probability measures.
\end{theorem*}

Of course, $d=2$ already answers the unique ergodicity problem. But the class of examples presented here seems at first sight like it could yield interesting different Choquet simplices arising as sets of invariant measures of metrisable universal minimal flows of amenable Polish groups. For each $d \ge 2$, we prove that the simplex of invariant measures on the universal minimal flow has uncountably many extreme points; we leave open the question of whether these simplices are affinely homeomorphic (which actually seems likely to the author). The construction presented here seems fairly flexible, and could conceivably be adapted in order to produce examples with a wider variety of simplices of invariant measures.

\bigskip
{\bf Concurrent work.} Before making this note public, I briefly circulated it among colleagues. Colin Jahel then mentioned to me that he and Noé de Rancourt also knew of a way to derive a negative answer to the unique ergodicity problem from the homogeneous dual Ramsey theorem. This is the topic of their forthcoming work \cite{Jahel-Rancourt}. Their example is however completely different, and both results were obtained independently.

\section{The examples}\label{s:examples}

We use the terminology of \cite{M}. Throughout the paper, we fix a positive interger $d$. We denote by $\mcK$ the class of finite Boolean algebras endowed with finitely additive probability measures $\mu_1,\ldots,\mu_d$ whiich take strictly positive rational values on each nonzero element. Embeddings are Boolean algebra embeddings which preserve each of the measures. If one wishes to work in a countable first-order language, one may simply add to the language of Boolean algebras unary predicates for $\mu_i(a)=q$, where $i\in \{1,\ldots,d\}$ and $q\in\Q\cap[0,1]$. 

We use bold letters to denote Boolean algebras endowed with additional structure, and the corresponding ordinary letters to denote the underlying Boolean algebras. We use the same notation for the measures on different structures, writing $\mu_i^A$ instead of $\mu_i$ whenever this prevents confusion.

The following result is a direct consequence of the arguments of \cite{M}; since those are presented in greater generality, we discuss the details for the reader's convenience.

\begin{prop}\label{p:example}
The class $\mcK$ is a Fra\"iss\'e class. Denote its limit by $\mathbf{M}$, and identify the underlying Boolean algebra of $\mathbf{M}$ with the algebra of clopen subsets of a Cantor space $X$. Then there exists a minimal homeomorphism $\varphi$ of $X$ whose ergodic invariant probability measures are exactly the $\mu_i$, $i\in \{1,\ldots,d\}$. Further, $\Aut(\mathbf{M})=G_\varphi$.
\end{prop}

\begin{proof}
The first point is straightforward and well-known; let us explain amalgamation. Let $\alpha\colon \bA\to \bB$, $\beta\colon \bA\to \bC$ be embeddings. As usual, the atoms of our amalgam $\bD$ are all the $b\otimes c$ where $b,c$ are atoms of $B,C$ respectively and, for some atom $a$ of $A$, $b\leq\alpha(a)$ and $c\leq\beta(a)$. We set
\[ \mu_i^D(b\otimes c)=\frac{\mu_i^B(b)\mu_i^C(c)}{\mu_i^A(a)}\ . \]

Summing first over $b$, or over $c$, shows that the natural embeddings of $\bB,\bC$ in $\bD$ preserve all the measures. This also gives the joint embedding property by taking for $\bA$ the trivial two-element Boolean algebra.

In the limit one can divide any nonzero element into $n$ pieces of equal measure for all the $\mu_i$ simultaneously, for any positive integer $n$. Thus the underlying Boolean algebra of $\mathbf{M}$ is atomless, so we can write $\mathbf{M}=(\Clop(X),(\mu_i)_{i=1,\ldots,d})$. We still denote by $\mu_i$ the corresponding Borel probability measures on $X$.

More generally, given a nonempty clopen $U$ and rational numbers $r_i$ such that $0<r_i<\mu_i(U)$ for all $i$, there exists a clopen $V\subseteq U$ such that $\mu_i(V)=r_i$ for all $i$. Indeed, all one needs to do is to split $U$ into two pieces of the appropriate measures in an extension of the algebra generated by $U$, then use the Fra\"iss\'e property of $\mathbf{M}$.

We can now prove that the convex hull $K$ of the $\mu_i$ is a dynamical simplex in the sence of \cite{M}. To see this, recall from \cite{M} that it is enough to check that $K$ is compact and convex, that all its elements are atomless and have full support, and that $K$ satisfies the Glasner--Weiss condition. The first assertions are easy to check from the above discussion. As for the last one, assume that $U,V$ are nonempty clopen and $\mu(U)<\mu(V)$ for all $\mu\in K$. Applying the preceding observation to $V$ and $r_i=\mu_i(U)$, we obtain a clopen $W\subseteq V$ such that $\mu_i(W)=\mu_i(U)$ for all $i$, hence $\mu(W)=\mu(U)$ for all $\mu\in K$. 

Consequently there exists a minimal homeomorphism $\varphi$ of $X$ whose set of invariant probability measures is equal to $K$. Note that the $\mu_i$ are mutually singula. Indeed, the vectors $(\mu_i(U))_{i=1,\ldots,d}$, as $U$ ranges over all clopen subsets of $X$, include all rational points of $]0,1[^d$. Using homogeneity, we see that for each $i$ there exists a Borel subset $A_i$ of $X$ such that $\mu_i(A_i)=1$ and $\mu_j(A_i)=0$ for all $j \ne i$.
Thus $\mu_1,\ldots,\mu_d$ are precisely the extreme points of $K$. Finally, the identification of $\Aut(\mathbf{M})$ with $G_\varphi$ follows from the result of Glasner--Weiss recalled in the introduction.
\end{proof}

\section{The Ramsey property}\label{s:ramsey}

As in \cite{KST}, a \emph{natural ordering} of a finite Boolean algebra $A$ is an ordering induced antilexicographically by a linear ordering of its atoms. Thus, given $a\ne b$ in $A$, $a<b$ if and only if the largest atom contained in $a\sdiff b$ is contained in $b$. We point out that the restriction of a natural ordering to a subalgebra is again natural: the atoms of the subalgebra are linearly ordered according to the largest atom of $A$ which they contain, and then the antilexicographical ordering on the subalgebra induced by this ordering of this atoms coincides with the restriction of the natural ordering of $A$.

Denote by $\mcK^*$ the class obtained by endowing elements of $\mcK$ with a natural ordering. 
Note that $\mcK^*$ is a Fra\"iss\'e class. Indeed, the amalgamation procedure described in \cite{KST} applies without change: the underlying Boolean algebra of the amalgam is precisely the one used in the proof of Proposition~\ref{p:example}, and the construction of the ordering of its atoms is independent of the measures.

Also, $\mcK^*$ is a reasonable expansion of $\mcK$. Given an embedding of $\bA$ into $\bB$ and an ordering of the atoms of $A$, one need only enumerate first the atoms of $B$ contained in the image of the first atom of $A$, then those contained in the image of the second atom, and so on.

Similarly to our earlier convention, a bold $\bA$ denotes a finite Boolean algebra endowed with $d$ probability measures (strictly positive and rational valued, as before) and a natural ordering.

Given $\bA,\bB \in \mcK^*$ we write $\emb{A}{B}$ for the set of embeddings of $\bA$ into $\bB$. Recall that $\mcK^*$ has the \emph{Ramsey property} if, given $\bA,\bB\in\mcK^*$ such that $\bA$ embeds in $\bB$, and a positive integer $r$, there exists $\bC\in\mcK^*$ such that for any $r$-coloring of $\emb{A}{C}$ there exists $\beta\in\emb{B}{C}$ for which $\{\beta\circ\alpha\colon\alpha\in\emb{A}{B}\}$ is monochromatic.

We use the following consequence of the homogeneous dual Ramsey theorem \cite[Theorem~2]{HKST}, which is pointed out in the introduction of \cite{HKST}.

\begin{theorem*}
The class of naturally ordered finite Boolean algebras endowed with a strictly positive rational probability measure has the Ramsey property.
\end{theorem*}

To see why this follows from the main theorem of \cite{HKST}, consider the subclass consisting of \emph{homogeneous} algebras, i.e.~those for which all atoms have the same measure. An embedding of a homogeneous algebra with $k$ atoms into one with $N$ atoms amounts to a partition of the $N$ atoms into $k$ classes of equal size; and composition of embeddings corresponds to coarsening partitions. Thus \cite[Theorem~2]{HKST} gives precisely the Ramsey property for this subclass. Since this subclass is cofinal (look at all measures involved, write them in the form $\frac{p_i}{N}$ for the same integer $N$, then split each atom of measure $\frac{p_i}{N}$ into $p_i$ consecutive atoms of measure $\frac{1}{N}$), the result claimed above follows from \cite[Proposition~5.3]{KST}.

We would like to apply this result separately to each of our measures. As a preparation for our construction, we make the following observation (which makes possible the ``small extension of a segment'' mentioned in the introduction; this enables us to produce a Ramsey witness where each measure under consideration assumes only strictly positive values).

\begin{lemma}\label{l:change}
Fix a finite set $\Omega$ of elements of $\mcK$. Then one can find a rational $t \in \left]0,1 \right[$, and strictly positive rational probability measures $\nu_i^A$ such that
\begin{equation}\label{e:change}
\forall \bA \in \Omega \quad \mu_i^A=(1-t)\nu_i^A+\frac{t}{d}\sum_{j=1}^d \nu_j^A \ .
\end{equation}
A Boolean algebra embedding of some $\bA \in \Omega$ into some $\bB \in \Omega$ preserves all the $\mu_i$ if and only if it preserves all the $\nu_i$.
\end{lemma}

\begin{proof}
Denote $\lambda^A = \frac{1}{d} \sum_{i=1}^d \mu_i^A$ the average of the $\mu_i^A$. 

Then set, for $t \in \left ]0,1 \right[$, 
\[\nu_{i,t}^A =\frac{\mu_i^A-t\lambda^A}{1-t}\ .\]

For $t$ small enough these measures are strictly positive, and for $t$ rational they take rational values.

By definition we have $\mu_i^A = (1-t) \nu_{i,t}^A + t \lambda^A $, so that
\[ \frac{1}{d} \sum_{i=1}^d \nu_{i,t}^A = \lambda^A .\]
This shows that condition \eqref{e:change} is satisfied. We choose a suitably small positive rational $t$ (which works for all $\bA \in \Omega$; remember that $\Omega$ is finite) and denote $\nu_{i,t}^A$ by $\nu_i^A$.

Clearly, a Boolean algebra embedding of some $\bA \in \Omega$ into some $\bB \in \Omega$ which preserves each $\mu_i^A$ also preserves their average, hence preserves each $\nu_i^A$. A similar argument (since the averages of the $\mu_i^A$ and the $\nu_i^A$ are the same) also works in the other direction, and we are done.
\end{proof}

We finally come to the main new result.

\begin{theorem}\label{t:ramsey}
The class $\mcK^*$ has the Ramsey property.
\end{theorem}

\begin{proof}
Fix $\bA, \bB\in\mcK^*$ such that $\bA$ embeds in $\bB$, and a positive integer $r$. Apply Lemma~\ref{l:change} (the notations of which we reuse) to $\Omega=\{\bA, \bB\}$. For $i\in \{1,\ldots,d\}$ let $\bA_i$ denote the ordered Boolean algebra $\bA$ endowed with the single measure $\nu_i^A$, and define $\bB_i$ similarly. Then $\emb{A}{B}$ can be identified with $\bigcap_{i=1,\ldots,d}\emb{A_i}{B_i}$.

Next, we apply a product argument (which takes as granted the Ramsey property in the one-measure case) in order to find naturally ordered finite Boolean algebras $\bC_i$, each endowed with a strictly positive rational probability measure $\rho_i$, such that for any $r$-coloring of
\[ \prod_{i=1,\ldots,d}\emb{A_i}{C_i}\]
there exist $\beta_i\in\emb{B_i}{C_i}$ for which all the $(\beta_i\circ\alpha_i)_{i=1,\ldots,d}$, $\alpha_i\in\emb{A_i}{B_i}$, have the same color. 

To achieve this, we apply a straightforward induction: assume that we have obtained the desired result for $d-1$ (the case $d=1$ being covered by \cite{HKST}). Use this to find $\bC_1,\ldots,\bC_{d-1}$. Then let $s$ be the cardinality of $\prod_{i=1}^{d-1} \emb{A_i}{C_i}$. Pick $\bC_d$ using the Ramsey property for $\bA_d,\bB_d$ and $r^s$ colors. Given a coloring $c$ of the above product, we associate to each $\gamma \in \emb{A_d}{C_d}$ the map 
\[ (\gamma_1,\ldots,\gamma_{d-1})\mapsto c(\gamma_1,\ldots,\gamma_{d-1},\gamma) \ .\]
There are at most $r^s$ such maps, hence we can find $\beta_d \in \emb{B_d}{C_d}$ such that the map associated to $\beta_d \circ \alpha_d$ does not depend on $\alpha_d \in \emb{A_d}{B_d}$. We are thus left with an $r$-coloring of $\prod_{i=1}^{d-1} \emb{A_i}{C_i}$, to which we apply the induction hypothesis.

Now that this is settled, we consider the Boolean algebra $C$ whose set of atoms is the disjoint union of the sets of atoms of the $C_i$, $i=1,\ldots,d$ (in other words, the Boolean algebra product of $C_1,\ldots,C_d$). We order the atoms of $C$ by putting the atoms of $C_1$ first (keeping their original ordering, of course), then those of $C_2$, and so on. We thus obtain a natural order on $C$. Recall that on each $C_j$ we have a strictly positive rational measure $\rho_j$.

Denoting by $\pi_i$ the projection onto $C_i$, we set
\[ \mu_i^C=(1-t)\rho_i\circ\pi_i+\frac{t}{d}\sum_{j=1}^d \rho_j\circ\pi_j\ .\]
Note that each $\rho_j\circ\pi_j$ vanishes on all the atoms outside the $j$-th summand, but each $\mu_i^C$ is strictly positive (again, this is why we used Lemma \ref{l:change} at the beginning). Thus $\bC\in\mcK^*$.

Given $\gamma_i\in\emb{A_i}{C_i}$, consider the map
\[ \gamma\colon a\mapsto (\gamma_1(a),\ldots,\gamma_d(a))\ .\]
Clearly $\gamma$ is a Boolean algebra embedding. It preserves the ordering since $\gamma_d$ does, and for all $i$ we have
\[ \mu_i^C\circ\gamma=(1-t)\nu_i^A+\frac{t}{d}\sum_{j=1}^{d}\nu_j^A=\mu_i^A\ .\]
Hence $\gamma\in\emb{A}{C}$. The same argument applies to induce an element of $\emb{B}{C}$ from a tuple of elements of $\emb{B_i}{C_i}$.

Fix a $r$-coloring of $\emb{A}{C}$. We may use it to color $\prod_{i=1}^d \emb{A_i}{C_i}$, assigning to $(\gamma_i)_{1 \le i\le d}$ the color of $\gamma=(\gamma_1,\ldots,\gamma_d)$. Pick $\beta_i\in\emb{B_i}{C_i}$ for which all the $(\beta_i\circ\alpha_i)_{i=1,\ldots,d}$, $\alpha_i\in\emb{A_i}{B_i}$, have the same color. Let $\beta\colon \bB\to \bC$ be the corresponding embedding. For any $\alpha\in\emb{A}{B}$, the embedding $\beta\circ\alpha$ corresponds to the tuple
\[ (\beta_1\circ\alpha,\ldots,\beta_d\circ\alpha)\ . \]
Since $\alpha$ belongs to each $\emb{A_i}{B_i}$, all these tuples have the same color, which concludes the proof.
\end{proof}

\section{The universal minimal flow}

We keep the notation of the preceding sections. Our remaining task is to check the ordering property.

\begin{prop}\label{p:ordering}
For any $\bA \in\mcK$ there exists $\bB \in\mcK$ such that, whatever natural orderings one puts on $\bA$ and $\bB$, the resulting ordered structure $\bA$ embeds in the ordered structure $\bB$.
\end{prop}

\begin{proof}
Apply Lemma~\ref{l:change} to $\bA$, and pick a common denominator $N$ for all the $\nu_j^A(a)$, where $a$ ranges over the atoms of $A$ and $j\in\{1,\ldots,d\}$. We let
\[ n_j(a)=N\nu_j^A(a)\ .\]
Note that, for each $j$, the $n_j(a)$ are strictly positive integers whose sum is equal to $N$.

As in the proof of Theorem~\ref{t:ramsey}, we form $B$ by taking $d$ disjoint sets of atoms, each of which this time has cardinality $N$. We say that an atom $b$ belonging to the $j$-th set is of type $j$, and set
\[
\mu_i^B(b)= \begin{cases} \frac{1-t}{N}+\frac{t}{Nd} &\text{if }i=j\ ,\\ \frac{t}{Nd}&\text{otherwise.}
\end{cases}
\]

Let us first forget the orderings. To embed $\bA$ into $\bB$, we may simply associate to each atom $a$ of $A$ a union of atoms of $B$ containing exactly $n_j(a)$ atoms of type $j$ for each $j$, making sure that these unions are pairwise disjoint. Indeed, denoting by $\alpha$ the Boolean algebra embedding thus obtained, we have
\[ \mu_i^B(\alpha(a)) =(1-t)\frac{n_i(a)}{N} +\frac{t}{d}\sum_{j=1}^d\frac{n_j(a)}{N} =\mu_i^A(a)\ . \]

Now endow $\bA,\bB$ with arbitrary natural orderings, and list their atoms in increasing order as $a_1<\ldots<a_k$ and $b_1<\ldots<b_{Nd}$ respectively. We would like to carry out the above construction in such a way that the largest atom of $B$ contained in $\alpha(a_l)$ is $b_{Nd-k+l}$ for all $l\in\{1,\ldots,k\}$.

We have to put at least one atom of each type in the image of each atom of $A$. Thus we may start by
putting $b_{Nd-k+l}$ in $\alpha(a_l)$ for each $l$. We can then distribute the remaining atoms arbitrarily so as to obtain the prescribed numbers of atoms of each type. Since all these atoms are smaller than the ones we have already used, $\alpha$ is order preserving.
\end{proof}

Applying \cite[Theorem~7.5(ii)]{KPT}, we are now able to describe the universal minimal flow.

\begin{theorem}\label{t:flow}
The universal minimal flow of $\Aut(\mathbf{M})$ is the space of all natural orderings of $M$ (i.e., those which induce a natural ordering on each finite subalgebra), endowed with the topology of pointwise convergence and the obvious action of $\Aut(\mathbf{M})$.
\end{theorem}

This universal minimal flow is metrisable. In view of Proposition~\ref{p:example}, this completes the proof of our main result. 

We conclude by pointing out that, as soon as $d\geq 2$, the universal minimal flow of $\Aut(\mathbf{M})$ admits many more ergodic invariant measures than its action on $X$. This suggests investigating which Choquet simplices arise in this way.

\begin{prop}
Assume that $d\geq 2$. Then the universal minimal flow of $\Aut(\mathbf{M})$ admits continuum many ergodic invariant probability measures.
\end{prop}

\begin{proof}
Denote by $Y$ the universal minimal flow of $G=\Aut(\mathbf{M})$. Given $s\in\{1,\ldots,d\}^{\N}$, we consider the probability measure
\[ \lambda_s=\bigotimes_{n\in\N}\mu_{s(n)} \]
on $X^\N$, which is invariant under the diagonal action of $G$.

We claim this $\lambda_s$ is ergodic (for the diagonal action). To see this, observe that, using amalgamation and homogeneity we can, given a finite subalgebra $A$ of $\Clop(X)$, find $g\in G$ such that
\[ \forall U,V\in A\ \forall i\in\{1,\ldots,d\}\quad
\mu_i(U\cap gV)=\mu_i(U)\mu_i(V)\ . \]

It follows that, given any clopen subset $C$ of $X^\N$, there exists $g\in G$ such that
\[ \lambda_s(C\cap gC)=\lambda_s(C)^2\ . \]
From this we deduce that $\lambda_s(B)= \lambda_s(B)^2$ for any invariant Borel subset $B$, whence $\lambda_s$ is ergodic (essentially the same argument actually gives that $\lambda_s$ is weakly mixing).

Next, we explain how to use this to produce uncountably many invariant ergodic measures on $Y$.
Denote by $D$ the set of injective sequences which enumerate a dense subset of $X$. Since all the $\mu_i$ are atomless, $\lambda_s$-almost every sequence is injective. Also, given a nonempty clopen $U$, and
letting $\delta=\min_{1\leq i\leq d}\mu_i(U)>0$, the probability that none of the first $n$ terms of our sequence belongs to $U$ is smaller than $(1-\delta)^n$. Since there are only countably many clopen subsets of $X$, it follows that $\lambda_s(D)=1$.

To any $(x_n)\in D$ we may associate an element of $Y$ by using the order in which $(x_n)$ visits the clopen subsets of $X$. Explicitly, given a finite subalgebra $A$ of $\Clop(X)$, we order its atoms by setting
\[ a<b\ \Leftrightarrow\
\min\{n\colon x_n\in a\}>\min\{n\colon x_n\in b\}\ . \]

The corresponding natural orderings are compatible with restriction to subalgebras, hence define a natural ordering of $\Clop(X)$. We thus obtain a Borel, $G$-equivariant map $\Phi\colon D\to Y$.

We now claim that $\Phi$ is injective. Indeed, let $(A_n)$ be an increasing sequence of finite
subalgebras of $\Clop(X)$ whose union is equal to $\Clop(X)$. Fix $(x_n)\in D$ and $k\geq 1$, and denote by $U_n$ the $k$-th largest atom of $A_n$ for the ordering induced by $\Phi((x_n))$ (whenever $A_n$ has at least $k$ atoms). For $n$ large enough, the points $x_1,\ldots,x_k$ belong to pairwise distinct atoms of $A_n$, so that $U_n$ is precisely the atom of $A_n$ containing $x_k$. Since the union of the $A_n$ separates
points, it follows that $x_k$ is uniquely determined by the ordering, which proves that $\Phi$ is injective.

It follows that $\Phi$ is a Borel isomorphism onto its image. Since the $\lambda_s$ are pairwise distinct and assign full measure to $D$, the $\Phi_* \lambda_s$ are pairwise distinct ergodic invariant measures on $Y$.
\end{proof}

One is led to wonder whether the construction above describes all the ergodic invariant measures on the universal minimal flow. If so, the corresponding dynamical simplex would simply be the set of all Borel probability measures on $\{1,\ldots,d\}^\N$ (in which case all our examples for $d \ge 2$ yield affinely homeomorphic simplices of invariant measures).

We end the paper with a question motivated by a curious feature of our construction: when ensuring the existence of two distinct ergodic invariant measures on the Cantor space, we immediately force the existence of continuum many on the universal minimal flow. Is there a structural reason for this?
More precisely, if an amenable Polish group with metrizable universal minimal flow is not uniquely ergodic, must its universal minimal flow admit continuum many ergodic invariant probability measures?

\printbibliography

\end{document}